\documentclass[12pt]{amsart}

\usepackage{amsmath}
\usepackage{amssymb}
\usepackage{latexsym}
\usepackage{graphicx} 
\usepackage{mathrsfs}
\usepackage{mathtools}
\usepackage{amsthm}
\usepackage{tikz}
\usetikzlibrary{cd}
\allowdisplaybreaks[4]

\usepackage[colorlinks,citecolor=blue,linkcolor=blue,linktocpage,unicode]{hyperref}

\numberwithin{equation}{section}
\numberwithin{figure}{section}

\newtheorem{thm}{Theorem}[section]
\newtheorem{prop}[thm]{Proposition}
\newtheorem{lemma}[thm]{Lemma}
\newtheorem{cor}[thm]{Corollary}

\newtheorem{conj}[thm]{Conjecture}

\theoremstyle{definition}
\newtheorem{example}[thm]{Example}
\newtheorem{defin}[thm]{Definition}
\newtheorem{remark}[thm]{Remark}

\DeclareMathOperator{\good}{Good}
\DeclareMathOperator{\id}{id}

\title[Directly indecomposable CNS quandles]{Directly indecomposable connected noninvolutory symmetric quandles with arbitrarily many good involutions}
\date{\today}

\author{Yasuhito Nakajima}
\address[Y. Nakajima]{Independent Researcher}
\email{yasuhito.nakajima.mathematics@gmail.com}

\author{Kentaro Yamaguchi}
\address[K. Yamaguchi]{Research Institute for Mathematical Sciences, Kyoto University, Kyoto 606-8502, Japan}
\email{c201596e@alm.icu.ac.jp}

\begin{document}
\begin{abstract}
We develop a systematic approach to studying the theoretical framework of symmetric quandles by leveraging the structural properties of finite groups, specifically the special linear groups $\mathrm{SL}(n,q)$.
As an application of this algebraic approach, we provide directly indecomposable counterexamples to a recent conjecture by Ta that no connected noninvolutory symmetric quandle (CNS quandle) admits multiple good involutions. 
More precisely, for every integer $k \geq 1$, we construct infinitely many pairwise nonisomorphic finite, directly indecomposable CNS quandles admitting exactly $k$ good involutions.
\end{abstract}

\maketitle

\tableofcontents

\section{Introduction}
\label{sec: introduction}

A \emph{quandle} \cite{MR638121,MR672410} equipped with a \emph{good involution} \cite{MR2371714}, known as a \emph{symmetric quandle} \cite{MR2657689}, serves as a powerful tool for studying unoriented or non-orientable knots.
The existence and classification of good involutions have been extensively studied (see, e.g., \cite{MR2657689,MR4688855,T2505,T2508,NY2604}).
In this context, equipping a single quandle with \emph{multiple} good involutions is of particular interest.
This multiplicity may provide an algebraic foundation for constructing multiparameter symmetric knot invariants.

From an algebraic perspective, the existence of a good involution can impose strong restrictions on the underlying structure of the quandle.
For instance, the identity map is a good involution on a quandle if and only if the quandle is involutory \cite{MR2657689}.
Since all previously known connected symmetric quandles admitting multiple good involutions were involutory,
Ta \cite{T2505} conjectured the following:
\begin{conj}[{\cite[Conjecture~11.8]{T2505}}] \label{conj: ta}
Let $(Q,\ast)$ be a connected noninvolutory quandle.
Then the number of good involutions on $(Q,\ast)$ is at most one.
\end{conj}

Hereafter, we abbreviate a connected noninvolutory symmetric quandle as a \emph{CNS quandle}.

Our previous work \cite{NY2608} established a general method for constructing a \emph{directly decomposable} CNS quandle and provided a counterexample to Conjecture~\ref{conj: ta} (see \cite[Example~6.8]{NY2608}).
Thus, a natural question remains whether there exists a \emph{directly indecomposable} CNS quandle that admits multiple good involutions.

To address this question and advance the theoretical framework of symmetric quandles, we develop a systematic approach leveraging the structural properties of finite groups.
We investigate the connected conjugation subquandles arising from conjugacy classes of the special linear group $\mathrm{SL}(n,q)$. 
This algebraic framework not only provides an answer to the existence problem in the strictly irreducible setting, but also classifies the possible numbers $k \geq 3$ of good involutions in the diagonal case based on the arithmetic properties of the parameters $n$ and $q$.

As a primary application of this approach, we completely resolve Ta's conjecture for directly indecomposable quandles.
We show that for every integer $k \geq 1$, there exists a directly indecomposable CNS quandle that admits exactly $k$ good involutions.
More precisely, we obtain the following complete characterization (Theorem~\ref{thm: the number}, Theorem~\ref{thm: spectrum}):

\begin{thm} \label{main thm: 1}
For every integer $n \geq 3$ and every odd prime power $q$, let $d \coloneqq \gcd(n, q-1)$, and let $k \geq 3$ be a divisor of $d$.
Let $\mathrm{SL}(n,q)$ denote the special linear group over the finite field $\mathbb{F}_{q}$ of order $q$.
Then the following are equivalent.
\begin{enumerate}
    \item There exists a diagonal matrix $A \in \mathrm{SL}(n,q) \setminus Z(\mathrm{SL}(n,q))$ such that the conjugation subquandle $Q_{A}$ arising from the conjugacy class of $A$ in $\mathrm{SL}(n,q)$ is a directly indecomposable CNS quandle admitting exactly $k$ good involutions.
    \item At least one of the following is satisfied:
    \begin{enumerate}
        \item $k$ is odd.
        \item $n/k$ is even.
        \item $(q-1)/k$ is even.
    \end{enumerate}
\end{enumerate}
Moreover, for every integer $k \geq 3$, there exist infinitely many pairs $(n,q)$ of an integer $n \geq 3$ and an odd prime power $q$ such that $k$ and $(n,q)$ satisfy condition (2) above.
\end{thm}
Note that Ta \cite[Theorem~6.7 and Corollary~6.11]{T2505} proved a general criterion for the existence of good involutions on conjugation subquandles. 
Theorem~\ref{main thm: 1} is a refinement of \cite[Corollary~6.11]{T2505} in the case of conjugation subquandles arising from conjugacy classes in $\mathrm{SL}(n,q)$.

Combining Proposition~\ref{prop: one good involution}, Proposition~\ref{prop: SL(4s,7)}, and Corollary~\ref{cor: the spectrum}, we have the following:

\begin{thm} \label{main thm: 2}
For every integer $k \geq 1$, there exist infinitely many pairwise nonisomorphic finite, directly indecomposable CNS quandles, each admitting exactly $k$ good involutions.
Moreover, each of these quandles arises from a conjugacy class in $\mathrm{SL}(n,q)$ for some $n \geq 3$ and some odd prime power $q$.
\end{thm}

\subsection{Outline}
This paper is organized as follows.
In Section~\ref{sec: quandle and good involutions}, we recall the notions of quandles and good involutions and collect some of their properties.
In Section~\ref{sec: cns quandles}, we investigate directly indecomposable CNS quandles arising from conjugacy classes in $\mathrm{SL}(n,q)$.
In Section~\ref{sec: estimate},
we prove the main results.
In Section~\ref{sec: example}, we provide examples.

\section{Preliminaries} \label{sec: quandle and good involutions}

\subsection{Quandles}

\begin{defin}[{\cite{MR638121,MR672410}}]\label{def: quandle}
A \emph{quandle} is a set $Q$ equipped with a binary operation $\ast \colon Q \times Q \to Q$ satisfying:
\begin{enumerate}
    \item $x\ast x = x$ for all $x \in Q$,
    \item the map $s_{y}\colon Q \to Q$ defined by $x \mapsto x \ast y$ is invertible for all $y \in Q$,
    \item $(x \ast y) \ast z = (x \ast z) \ast (y \ast z)$ for all $x,y,z \in Q$. 
\end{enumerate}
\end{defin}

The quandle axioms correspond to the Reidemeister moves from knot theory.

\begin{remark} \label{remark: dual quandle}
Let $(Q,\ast)$ be a quandle.
The second axiom implies that there exists a \emph{dual} (or \emph{inverse}) operation $\ast^{-1} \colon Q \times Q \to Q$ satisfying $x \ast^{-1}y \coloneqq s_{y}^{-1}(x)$ for all $x,y \in Q$.
Moreover, the pair $(Q,\ast^{-1})$ is also a quandle, which is called the \emph{dual quandle} of $(Q,\ast)$. 
\end{remark}

Several notions appearing in group theory can be defined analogously in quandle theory.

\begin{defin}
Let $(Q_{1},\ast_{1}), (Q_{2},\ast_{2})$ be quandles.
A map $f\colon Q_{1} \to Q_{2}$ is a \emph{quandle homomorphism} if it satisfies $f(x \ast_{1} y) = f(x) \ast_{2} f(y)$ for all $x,y \in Q_{1}$.
A map $f\colon Q_{1} \to Q_{2}$ is a \emph{quandle isomorphism} if it is a bijective quandle homomorphism.
$(Q_{1},\ast_{1})$ is \emph{isomorphic} to $(Q_{2},\ast_{2})$ if there exists a quandle isomorphism from $Q_{1}$ to $Q_{2}$.
\end{defin}

\begin{defin}
Let $(Q,\ast)$ be a quandle.
The set of all quandle isomorphisms from $Q$ to itself is denoted by $\operatorname{Aut}(Q,\ast)$. $\operatorname{Aut}(Q,\ast)$ is a group under composition of maps, which is called the \emph{automorphism group}.
\end{defin}

\begin{defin}
The \emph{inner automorphism group} $\operatorname{Inn}(Q,\ast)$ of a quandle $(Q,\ast)$ is the subgroup of $\operatorname{Aut}(Q,\ast)$ generated by $\{s_{y} \mid y \in Q\}$.
The \emph{displacement group} $\operatorname{Dis}(Q,\ast)$ of a quandle $(Q,\ast)$ is the subgroup of $\operatorname{Aut}(Q,\ast)$ generated by $\{s_{x}s_{y}^{-1} \mid x,y \in Q\}$.
\end{defin}

\begin{defin}
Let $(Q,\ast)$ be a quandle and $(Q,\ast^{-1})$ the dual quandle.
A map $f \colon Q \to Q$ is a \emph{quandle antiautomorphism} if it is a quandle automorphism from $(Q,\ast)$ to $(Q,\ast^{-1})$. 
A quandle $(Q,\ast)$ is \emph{self-dual} if there exists a quandle antiautomorphism of $(Q,\ast)$.
\end{defin}

We provide some important classes of quandles.
\begin{defin}
Let $(Q,\ast)$ be a quandle.
\begin{enumerate}
    \item $(Q,\ast)$ is \emph{involutory} or a \emph{kei} if $\ast = \ast^{-1}$ (cf. \cite{MR21002}).
    \item $(Q,\ast)$ is \emph{homogeneous} if the automorphism group $\operatorname{Aut}(Q,\ast)$ acts transitively on $Q$.
    \item $(Q,\ast)$ is \emph{connected} if the inner automorphism group $\operatorname{Inn}(Q,\ast)$ acts transitively on $Q$.
    \item $(Q,\ast)$ is \emph{faithful} if $s_{x} = s_{y}$ implies $x = y$ for every $x,y \in Q$.
\end{enumerate}
\end{defin}

We list some known facts.

\begin{lemma} \label{lem: dis is normal of inn}
The displacement group $\operatorname{Dis}(Q,\ast)$ of a quandle $(Q,\ast)$ is a normal subgroup of the inner automorphism group $\operatorname{Inn}(Q,\ast)$.
\end{lemma}

\begin{lemma} \label{lem: dis of nontrivial connected}
If a quandle $(Q,\ast)$ is connected and $\lvert Q \rvert > 1$, then the displacement group $\operatorname{Dis}(Q,\ast)$ is not trivial.
\end{lemma}

\begin{example}\label{eg: trivial quandle}
Let $Q$ be a nonempty set.
Define the binary operation $\ast \colon Q \times Q \to Q$ by $x \ast y \coloneqq x$. 
The pair $(Q,\ast)$ is a quandle, which is called a \emph{trivial quandle}.
Note that every trivial quandle is involutory.
\end{example}

\subsection{Good involutions}

\begin{defin}[{\cite{MR2371714,MR2657689}}]\label{def: good involutions}
Let $(Q,\ast)$ be a quandle. 
An involution $\rho \colon Q \to Q$ is a \emph{good involution} if it satisfies the following conditions:
\begin{enumerate}
    \item $\rho(x\ast y) = \rho(x) \ast y$ for any $x, y \in Q$,
    \item $x \ast \rho(y) = x \ast^{-1} y$ for any $x,y \in Q$.
\end{enumerate}
A \emph{symmetric quandle} is a quandle $(Q,\ast)$ equipped with a good involution $\rho$ on $(Q,\ast)$.
The set of good involutions on $(Q,\ast)$ is denoted by $\good(Q,\ast)$.
\end{defin}

Since a good involution on a quandle is a quandle antiautomorphism,
symmetric quandles are self-dual.

The following are some known examples of symmetric quandles.

\begin{example}
    Let $(Q,\ast)$ be a trivial quandle.
    Every involution on $Q$ is a good involution on $(Q,\ast)$, i.e. $\good(Q,\ast) = \operatorname{Inv}(Q)$, where $\operatorname{Inv}(Q)$ denotes the set of all involutions on $Q$. 
\end{example}

Conversely, Kamada and Oshiro \cite[Proposition~3.1]{MR2657689} showed that if every involution on $Q$ is a good involution on a quandle $(Q,\ast)$, then $(Q,\ast)$ is a trivial quandle.

\begin{example}
    Let $(Q,\ast)$ be an involutory quandle.
    The identity map on $Q$ is a good involution on $(Q,\ast)$, i.e. $\id_{Q} \in \good(Q,\ast)$. 
\end{example}

Conversely, Kamada and Oshiro \cite[Proposition~3.4]{MR2657689} showed that if the identity map on $Q$ is a good involution on a quandle $(Q,\ast)$, then $(Q,\ast)$ is involutory.

The following proposition indicates that to find quandles admitting multiple good involutions, we must consider non-faithful quandles.

\begin{prop}[{\cite[Proposition~5.1]{T2505}}]
Let $(Q,\ast)$ be a quandle.
If $(Q,\ast)$ is faithful, then $\lvert \good(Q,\ast) \rvert \leq 1$.
\end{prop}

From the viewpoint of knot theory, 
the \emph{symmetric quandle homology group} \cite{MR2657689} of a symmetric quandle provides cocycle invariants for links and surface-links that are not necessarily oriented or orientable.
For instance, Oshiro \cite{MR2796229} determined the symmetric quandle homology groups arising from trivial quandles.
Given distinct good involutions $\rho_{1}, \ldots, \rho_{k}$ on a single quandle $X$, one can construct multiple homology groups $H^{Q,\rho_{1}}_{\ast}(X), \ldots, H^{Q,\rho_{k}}_{\ast}(X)$. 
These homology groups may yield distinct knot invariants.

\subsection{Direct indecomposability of quandles}
\label{subsec: direct indecomposability}

\begin{defin}\label{def: direct product}
Let $(Q_{1},\ast_{1}),(Q_{2},\ast_{2})$ be quandles.
We define a binary operation $\ast \colon (Q_{1} \times Q_{2}) \times (Q_{1} \times Q_{2}) \to Q_{1} \times Q_{2}$ on the Cartesian product $Q_{1} \times Q_{2}$ by 
\begin{equation*}
    (x_{1},x_{2}) \ast (y_{1},y_{2})
    \coloneqq 
    (x_{1} \ast_{1} y_{1}, x_{2}\ast_{2}y_{2}).
\end{equation*}
The pair $(Q_{1}\times Q_{2}, \ast)$ is a quandle, which is called a \emph{direct product of quandles}. 
\end{defin}

\begin{defin}\label{def: directly indecomposable}
A quandle $(Q,\ast)$ with $|Q| > 1$ is \emph{directly indecomposable} if whenever $(Q,\ast)$ is isomorphic to a direct product of two quandles $(Q_1, \ast_1), (Q_2,\ast_2)$, either $(Q_1, \ast_1)$ or $(Q_2,\ast_2)$ is a trivial quandle on a one-element set.
Otherwise, $(Q,\ast)$ is \emph{directly decomposable}.
\end{defin}

The involutivity and connectedness of a direct product of quandles are determined by those of its components.

\begin{lemma}\label{lem: product of connected or involutory}
Let $(Q_{1},\ast_{1}),(Q_{2},\ast_{2})$ be quandles.
The following hold.
\begin{enumerate}
    \item If at least one of the quandles $(Q_{1},\ast_{1}),(Q_{2},\ast_{2})$ is noninvolutory, then the direct product $(Q_{1}\times Q_{2}, \ast)$ is noninvolutory.
    \item If the quandles $(Q_{1},\ast_{1}),(Q_{2},\ast_{2})$ are connected, then the direct product $(Q_{1}\times Q_{2}, \ast)$ is connected.
\end{enumerate}
\end{lemma}

In our previous work, we established the complete decomposition of good involutions on the direct product of a finite family of nontrivial connected quandles.

\begin{prop}[{\cite[Theorem~1.4]{NY2608}}] \label{prop: decomposition of good involutions}
Let $\{(Q_{i},\ast_{i})\}_{i = 1,\ldots,n}$ be a finite family of nontrivial connected quandles.
Let $(\prod_{i=1}^{n} Q_{i},\ast)$ denote their direct product.
Then there is a canonical bijection
\begin{equation*}
    \good (\prod_{i=1}^{n} Q_{i},\ast) \cong \prod_{i=1}^{n} \good (Q_{i},\ast_{i}).
\end{equation*}
\end{prop}

Lemma~\ref{lem: product of connected or involutory} and Proposition~\ref{prop: decomposition of good involutions} imply that for a connected involutory quandle $(Q_{1},\ast_{1})$ equipped with multiple good involutions and a CNS quandle $(Q_{2},\ast_{2})$, their direct product $(Q_{1}\times Q_{2},\ast)$ is a CNS quandle equipped with multiple good involutions.
Thus, from an algebraic perspective, direct indecomposability is essential for estimating the number of good involutions.

The following results are useful for determining whether a given quandle is directly indecomposable.

\begin{prop}[{\cite[Lemma~2.5]{BS2509}}]
Let $(Q_{1},\ast_{1}),(Q_{2},\ast_{2})$ be quandles and $(Q_{1},\ast_{1})\times (Q_{2},\ast_{2})$ denote their direct product.
Then there is a canonical isomorphism 
\begin{equation*}
    \operatorname{Dis}((Q_{1},\ast_{1})\times (Q_{2},\ast_{2})) \cong \operatorname{Dis}(Q_{1},\ast_{1}) \times \operatorname{Dis}(Q_{2},\ast_{2}).
\end{equation*}
\end{prop}
\begin{cor}\label{cor: indecomp}
Let $(Q,\ast)$ be a connected quandle with $\lvert Q \rvert > 1$.
If the displacement group $\operatorname{Dis}(Q,\ast)$ is directly indecomposable, then $(Q,\ast)$ is directly indecomposable.
\end{cor}
\begin{proof}
Suppose that $(Q,\ast) \cong (Q_{1},\ast_{1}) \times (Q_{2},\ast_{2})$ with $\lvert Q_{1} \rvert, \lvert Q_{2} \rvert >1$. 
Both factors are connected, and their displacement groups are nontrivial by Lemma~\ref{lem: dis of nontrivial connected}. By the preceding proposition, 
\begin{equation*}
    \operatorname{Dis}(Q,\ast) \cong \operatorname{Dis}(Q_{1},\ast_{1}) \times \operatorname{Dis}(Q_{2},\ast_{2}),
\end{equation*}
which contradicts direct indecomposability.
\end{proof}

\section{Directly indecomposable CNS quandles}
\label{sec: cns quandles}

\subsection{Conjugation subquandles and Good involutions}

Conjugation subquandles are central objects in the present paper.
Here, we list some known results from the literature.

\begin{defin}\label{def: conjugation quandle}
Let $G$ be a group and $X$ a conjugacy class of $G$.
Define the binary operation $\ast \colon X \times X \to X$ by $g\ast h \coloneqq h^{-1}gh$.
The pair $(X,\ast)$ is a quandle, which is called a \emph{conjugation subquandle}.
\end{defin}

Filipi \cite{F2503} studied the condition of the connectedness of conjugation subquandles.

\begin{prop}[{\cite[Theorem~3.4]{F2503}}]
Let $G$ be a group and $X$ a conjugacy class of $G$.
The conjugation subquandle $(X,\ast)$ is connected if and only if $X$ is a conjugacy class of the group $\langle X \rangle$ generated by $X$.
\end{prop}

Ta \cite{T2505} studied the condition of the existence of good involutions on conjugation subquandles.

\begin{prop}[{\cite[Corollary 6.11]{T2505}}]
Let $G$ be a group, and let $\operatorname{Conj}(X)$ be a connected subquandle of the conjugation quandle $\operatorname{Conj}(G)$. 
A map $\rho \colon X \to X$ is a good involution on $\operatorname{Conj}(X)$ if and only if there exists a central element $z \in Z(\langle X \rangle)$ in the group $\langle X \rangle$ generated by $X$ such that 
\begin{equation*}
    \rho(x) = zx^{-1}
\end{equation*} 
for all $x \in X$.
In particular, 
\begin{equation*}
    \lvert \good (\operatorname{Conj}(X)) \rvert \leq \lvert Z(\langle X \rangle) \rvert.
\end{equation*}
\end{prop}

\subsection{Conjugation subquandles $Q_{A}$ in the finite group $\mathrm{SL}(n,q)$}

Let $\mathrm{SL}(n,q)$ denote the special linear group over the finite field $\mathbb{F}_{q}$ of order $q$.
In this section, we consider conjugation subquandles in the finite group $\mathrm{SL}(n,q)$ and determine their connectedness, direct indecomposability and involutivity.

\begin{lemma}\label{lem: conjugacy class}
Suppose that $n \geq 3$ and $q$ is an odd prime power.
Let $A \in \mathrm{SL}(n,q) \setminus Z(\mathrm{SL}(n,q))$ be a non-central element, and let $X_{A}$ denote the conjugacy class of $A$ in $\mathrm{SL}(n,q)$.
Then we have $\langle X_{A} \rangle = \mathrm{SL}(n,q)$.
\end{lemma}
\begin{proof}
Let $N \coloneqq \langle X_{A} \rangle$. 
Since $A \in N$ and $A \notin Z(\mathrm{SL}(n,q))$, it follows that $N \nsubseteq Z(\mathrm{SL}(n,q))$.

Let $\pi \colon \mathrm{SL}(n,q) \to \mathrm{SL}(n,q){/Z(\mathrm{SL}(n,q))} = \mathrm{PSL}(n,q)$ denote the natural projection.
$N \nsubseteq Z(\mathrm{SL}(n,q)) = \ker\pi$ implies that $\pi(N)$ is not the trivial group. 
Since $N$ is a normal subgroup of $\mathrm{SL}(n,q)$, it follows that $\pi(N)$ is also a normal subgroup of $\mathrm{PSL}(n,q)$.
Since $\mathrm{PSL}(n,q)$ is a nonabelian simple group for every $n \geq 3$ and every odd prime power $q$, it follows that $\pi(N) = \mathrm{PSL}(n,q)$, i.e. $NZ(\mathrm{SL}(n,q)) = \mathrm{SL}(n,q)$.

Since $\mathrm{SL}(n,q)$ is a perfect group, it follows that for all $n_{1},n_{2} \in N$ and all $z_{1},z_{2} \in Z(\mathrm{SL}(n,q))$, we have 
$[n_{1}z_{1},n_{2}z_{2}] = [n_{1},n_{2}]$. 
Thus, 
\begin{align*}
    \mathrm{SL}(n,q) 
    &= [\mathrm{SL}(n,q),\mathrm{SL}(n,q)]\\
    &= [NZ(\mathrm{SL}(n,q)),NZ(\mathrm{SL}(n,q))]\\
    &= [N,N] \subseteq N,
\end{align*}
which implies that $N = \mathrm{SL}(n,q)$.
\end{proof}
\begin{prop}\label{prop: directly indecomposable cn}
Suppose that $n \geq 3$ and $q$ is an odd prime power.
Let $A \in \mathrm{SL}(n,q) \setminus Z(\mathrm{SL}(n,q))$ be a non-central element, and let $X_{A}$ denote the conjugacy class of $A$ in $\mathrm{SL}(n,q)$.
The conjugation subquandle $Q_{A} \coloneqq (X_{A},\ast)$ satisfies the following:
\begin{enumerate}
    \item $Q_{A}$ is connected.
    \item $\operatorname{Dis}(Q_{A}) = \operatorname{Inn}(Q_{A}) \cong \mathrm{PSL}(n,q)$.
    \item $Q_{A}$ is directly indecomposable.
    \item $Q_{A}$ is involutory if and only if $A^2 \in Z(\mathrm{SL}(n,q))$.
\end{enumerate}
\end{prop}
\begin{proof}
First, we prove (1).
By Lemma~\ref{lem: conjugacy class}, $\langle X_{A} \rangle = \mathrm{SL}(n,q)$. Since $X_{A}$ is a single conjugacy class, $Q_{A}$ is connected by \cite[Theorem~3.4]{F2503}.

Next, we prove (2).
Since $\langle X_{A} \rangle = \mathrm{SL}(n,q)$ by Lemma~\ref{lem: conjugacy class}, the image of the conjugation action of $\mathrm{SL}(n,q)$ on $X_{A}$ is $\operatorname{Inn}(Q_{A})$, and its kernel is $Z(\mathrm{SL}(n,q))$. Thus, by the Homomorphism theorem, we have $\operatorname{Inn}(Q_{A}) \cong \mathrm{PSL}(n,q)$.

Since $A \notin Z(\mathrm{SL}(n,q))$, we have $\lvert X_{A} \rvert > 1$.
Lemma \ref{lem: dis is normal of inn} and Lemma \ref{lem: dis of nontrivial connected} imply that the displacement group $\operatorname{Dis}(Q_{A})$ is a nontrivial normal subgroup of $\operatorname{Inn}(Q_{A})$.
Here, since $\operatorname{Inn}(Q_{A}) \cong \mathrm{PSL}(n,q)$ is a nonabelian simple group for every $n \geq 3$ and every odd prime power $q$,
it follows that $\operatorname{Dis}(Q_{A}) = \operatorname{Inn}(Q_{A}) \cong \mathrm{PSL}(n,q)$.
In particular, $\operatorname{Dis}(Q_{A})$ is a simple group.

We prove (3).
Since $\operatorname{Dis}(Q_{A}) = \operatorname{Inn}(Q_{A}) \cong \mathrm{PSL}(n,q)$ is a simple group, $\operatorname{Dis}(Q_{A})$ is directly indecomposable. 
Thus, $Q_{A}$ is directly indecomposable by Corollary~\ref{cor: indecomp}.

Finally, we prove (4).
If $Q_{A}$ is involutory, then $(g \ast h) \ast h = g$ for all $g,h \in X_{A}$, i.e. $h^{-2}gh^2 = g$. 
Since $\langle X_{A} \rangle = \mathrm{SL}(n,q)$, $h^2$ commutes with every element of $\mathrm{SL}(n,q)$, and hence $h^2 \in Z(\mathrm{SL}(n,q))$ for all $h \in X_{A}$.
In particular, $A^2 \in Z(\mathrm{SL}(n,q))$.
Conversely, if $A^2 \in Z(\mathrm{SL}(n,q))$, then $(h^{-1}Ah)^2 \in Z(\mathrm{SL}(n,q))$ for all $h \in \mathrm{SL}(n,q)$. 
Indeed, $(h^{-1}Ah)^2 = h^{-1}A^2 h = A^2 \in Z(\mathrm{SL}(n,q))$.
Thus, we have 
\begin{align*}
    (g^{-1}Ag) \ast (h^{-1}Ah) &= (h^{-1}Ah)^{-1} (g^{-1}Ag) (h^{-1}Ah) \\
    &= (h^{-1}Ah)^{-1} (g^{-1}Ag) (h^{-1}Ah)^2 (h^{-1}Ah)^{-1} \\
    &= (h^{-1}Ah)^2 (h^{-1}Ah)^{-1} (g^{-1}Ag) (h^{-1}Ah)^{-1} \\
    &= (h^{-1}Ah) (g^{-1}Ag) (h^{-1}Ah)^{-1} \\
    &= (g^{-1}Ag) \ast^{-1} (h^{-1}Ah)
\end{align*}
for all $g,h \in \mathrm{SL}(n,q)$. Therefore, $Q_{A}$ is involutory.
\end{proof}
\begin{cor}
Suppose that $n \geq 3$ and $q$ is an odd prime power.
Let $A \in \mathrm{SL}(n,q) \setminus Z(\mathrm{SL}(n,q))$, and let $X_{A}$ denote the conjugacy class of $A$ in $\mathrm{SL}(n,q)$.
Then the conjugation subquandle $Q_{A} = (X_{A},\ast)$ is a directly indecomposable connected noninvolutory quandle if and only if $A^2 \notin Z(\mathrm{SL}(n,q))$.
\end{cor}

\subsection{Good involutions on $Q_{A}$}

In this section, we establish the existence of good involutions on the directly indecomposable connected quandles in Proposition~\ref{prop: directly indecomposable cn}.

Hereafter, we suppose that $n \geq 3$ and $q$ is an odd prime power.
Let $A = \operatorname{diag}(a_{1},\ldots,a_{n}) \in \mathrm{SL}(n,q) \setminus Z(\mathrm{SL}(n,q))$ be a diagonal matrix.

We denote the \emph{multiset} of diagonal entries in $A$ by 
\begin{equation*}
    \mathcal{M}_{A} \coloneqq [a_{1},\ldots,a_{n}].
\end{equation*}
For a multiset $\mathcal{M}_{A}$, we define its inverse multiset $\mathcal{M}_{A}^{-1}$ by 
\begin{equation*}
    \mathcal{M}_{A}^{-1} \coloneqq [a_{1}^{-1},\ldots, a_{n}^{-1}].
\end{equation*}

Let $\mathbb{F}_{q}^{\ast} \coloneqq \mathbb{F}_{q} \setminus \{0\}$.
The \emph{multiplicity function} $m_{A} \colon \mathbb{F}_{q}^{\ast} \to \mathbb{Z}_{\geq 0}$ of $A$ is defined by 
\begin{equation*}
    m_{A}(x) \coloneqq \lvert \{i \mid a_{i} = x \} \rvert.
\end{equation*}

The following lemma is straightforward.
\begin{lemma}
Let $A = \operatorname{diag}(a_{1},\ldots,a_{n})$ be a diagonal matrix whose entries are in $\mathbb{F}_{q}^{\ast}$.
Then the following are equivalent:
\begin{enumerate}
    \item $A \in \mathrm{SL}(n,q)$.
    \item $\displaystyle\prod_{i=1}^{n} a_{i} = 1$.
    \item $\displaystyle\sum_{x \in \mathbb{F}_{q}^{\ast}}m_{A}(x) = n$ and $\displaystyle\prod_{x \in \mathbb{F}_{q}^{\ast}} x^{m_{A}(x)} = 1$.
\end{enumerate}
\end{lemma}

\begin{lemma} \label{lem: conjugacy class and multiset}
Let $A, B \in \mathrm{SL}(n,q)$ be diagonal matrices.
Then $A$ is conjugate to $B$ in $\mathrm{SL}(n,q)$ if and only if $\mathcal{M}_{A} = \mathcal{M}_{B}$.
\end{lemma}
\begin{proof}
Let $A = \operatorname{diag}(a_{1},\ldots,a_{n})$ and $B = \operatorname{diag}(b_{1},\ldots,b_{n})$.
If $A$ is conjugate to $B$ in $\mathrm{SL}(n,q)$, then $A$ is conjugate to $B$ in $\mathrm{GL}(n,q)$.
Thus, the characteristic polynomial of $A$ is equal to that of $B$.
Since $A$ and $B$ are diagonal, it follows that the characteristic polynomials $\chi_{A},\chi_{B}$ are given as follows:
\begin{equation*}
    \chi_{A}(t) = \prod_{i=1}^{n}(t - a_{i}), \; 
    \chi_{B}(t) = \prod_{i=1}^{n}(t - b_{i}).
\end{equation*} 
Therefore, $\mathcal{M}_{A} = \mathcal{M}_{B}$.

Conversely, if $\mathcal{M}_{A} = \mathcal{M}_{B}$, then there exists a permutation matrix $P \in \mathrm{GL}(n,q)$ such that $PAP^{-1} = B$.
Let $\delta \coloneqq \det P$ and $D \coloneqq \operatorname{diag}(\delta^{-1},1,\ldots,1) \in \mathrm{GL}(n,q)$.
We define $S \coloneqq DP$. Since $\det S = \delta^{-1}\delta = 1$, it follows that $S \in \mathrm{SL}(n,q)$.
Moreover, since $D$ and $B$ are diagonal, we have $DB = BD$.
Thus, 
\begin{equation*}
    SAS^{-1} = (DP)A(P^{-1}D^{-1}) = DBD^{-1} = B.
\end{equation*}
Therefore, $A$ is conjugate to $B$ in $\mathrm{SL}(n,q)$.
\end{proof}

\begin{defin}
Let $A = \operatorname{diag}(a_{1},\ldots,a_{n}) \in \mathrm{SL}(n,q)$ be a diagonal matrix.
Then we define the following:
\begin{enumerate}
    \item $K_{A} \coloneqq \{\xi \in Z(\mathrm{SL}(n,q)) \mid \xi\mathcal{M}_{A} = \mathcal{M}_{A} \}$.
    \item $T_{A} \coloneqq \{\xi \in Z(\mathrm{SL}(n,q)) \mid \xi\mathcal{M}_{A}^{-1} = \mathcal{M}_{A} \}$.
\end{enumerate}
Here, we define $\xi\mathcal{M}_{A} \coloneqq [\zeta a_{1},\ldots, \zeta a_{n}]$ for $\xi = \zeta E_{n} \in Z(\mathrm{SL}(n,q))$.
\end{defin}

\begin{lemma} \label{lem: KA TA properties}
Let $A \in \mathrm{SL}(n,q)$ be a diagonal matrix.
Then we have the following:
\begin{enumerate}
    \item $K_{A}$ is a subgroup of $Z(\mathrm{SL}(n,q))$.
    \item If $T_{A} \neq \emptyset$, then for any fixed $\xi_{0} \in T_{A}$, we have $T_{A} = \xi_{0}K_{A}$.
\end{enumerate}
\end{lemma}
\begin{proof}
First, we prove (1).
It is straightforward to see that the identity element $E_{n}$ of $Z(\mathrm{SL}(n,q))$ is in $K_{A}$.
If $\xi_{1},\xi_{2} \in K_{A}$, then 
\begin{equation*}
    \xi_{1}\xi_{2}\mathcal{M}_{A} = \xi_{1}(\xi_{2}\mathcal{M}_{A}) = \xi_{1}\mathcal{M}_{A} = \mathcal{M}_{A},
\end{equation*}
i.e. $\xi_{1}\xi_{2} \in K_{A}$.
If $\xi\mathcal{M}_{A} = \mathcal{M}_{A}$, then $\mathcal{M}_{A} = \xi^{-1}\mathcal{M}_{A}$, i.e. $\xi^{-1} \in K_{A}$.
Therefore, $K_{A}$ is a subgroup of $Z(\mathrm{SL}(n,q))$.

Next, we prove (2).
Assume that $T_{A} \neq \emptyset$ and fix $\xi_{0} \in T_{A}$.
Since $\xi_{0} \mathcal{M}_{A}^{-1} = \mathcal{M}_{A}$, it follows that $\mathcal{M}_{A}^{-1} = \xi_{0}^{-1}\mathcal{M}_{A}$.
Thus, $\xi \in T_{A}$ if and only if $\xi(\xi_{0}^{-1}\mathcal{M}_{A}) = \mathcal{M}_{A}$, which is equivalent to $\xi\xi_{0}^{-1} \in K_{A}$.
Therefore, we have $T_{A} = \xi_{0}K_{A}$.
\end{proof}

The following proposition refines the result by Ta \cite[Corollary~6.11]{T2505} in the case of conjugation subquandles obtained from the conjugacy classes of diagonal matrices in $\mathrm{SL}(n,q)$.

\begin{prop}\label{prop: refinement of ta}
Let $A \in \mathrm{SL}(n,q) \setminus Z(\mathrm{SL}(n,q))$ be a non-central diagonal matrix.
Then we have 
\begin{equation*}
    \good(Q_{A}) = \{\rho_{\xi} \mid \xi \in T_{A} \},
\end{equation*}
where the map $\rho_{\xi}$ is defined by 
\begin{equation*}
    \rho_{\xi}(x) \coloneqq \xi x^{-1}.
\end{equation*}
Moreover, if $T_{A} \neq \emptyset$, then we have $\lvert \good(Q_{A}) \rvert = \lvert T_{A} \rvert = \lvert K_{A} \rvert$ and $\lvert \good(Q_{A}) \rvert$ is a divisor of $d \coloneqq \gcd(n,q-1)$.
\end{prop}
\begin{proof}
By Lemma~\ref{lem: conjugacy class}, $\langle X_{A} \rangle = \mathrm{SL}(n,q)$, and by Proposition~\ref{prop: directly indecomposable cn} (1), $Q_{A}$ is connected.
By \cite[Corollary~6.11]{T2505}, every good involution on $Q_A$ is of the form $\rho(x) = z x^{-1}$ for some $z \in Z(\mathrm{SL}(n,q))$ satisfying $z X_A^{-1} = X_A$.
Conversely, for any $z \in Z(\mathrm{SL}(n,q))$ satisfying $z X_A^{-1} = X_A$, the map $x \mapsto z x^{-1}$ defines a good involution on $Q_A$.

Write $z = \zeta E_{n}$ for some $\zeta \in \mathbb{F}_{q}^{\ast}$ with $\zeta^n = 1$.
Since $z \in Z(\mathrm{SL}(n,q))$, for any $x = gAg^{-1} \in X_{A}$ with $g \in \mathrm{SL}(n,q)$, we have 
\begin{equation*}
    zx^{-1} = z(gA^{-1}g^{-1}) = g(zA^{-1})g^{-1}.
\end{equation*}
Thus, $zx^{-1} \in X_{A}$ for all $x \in X_{A}$ if and only if $zA^{-1} \in X_{A}$.
Since $A = \operatorname{diag}(a_{1},\ldots,a_{n})$, we have $zA^{-1} = \operatorname{diag}(\zeta a_{1}^{-1},\ldots,\zeta a_{n}^{-1})$.
By Lemma~\ref{lem: conjugacy class and multiset}, $zA^{-1} \in X_{A}$ if and only if $\zeta \mathcal{M}_{A}^{-1} = \mathcal{M}_{A}$, which is equivalent to $z \in T_{A}$.
Therefore, $\good(Q_{A}) = \{\rho_{\xi} \mid \xi \in T_{A} \}$.

Now suppose that $T_{A} \neq \emptyset$.
Since the assignment $\xi \mapsto \rho_\xi$ gives a bijection between $T_A$ and $\good(Q_A)$, we have $\lvert \good(Q_{A}) \rvert = \lvert T_{A} \rvert$.
By Lemma~\ref{lem: KA TA properties} (2), we have $\lvert T_{A} \rvert = \lvert K_{A} \rvert$.
Furthermore, since $K_{A}$ is a subgroup of $Z(\mathrm{SL}(n,q))$ by Lemma~\ref{lem: KA TA properties} (1) and $\lvert Z(\mathrm{SL}(n,q)) \rvert = d = \gcd(n,q-1)$, Lagrange's Theorem implies that $\lvert \good(Q_{A}) \rvert = \lvert K_A \rvert$ divides $d$.
\end{proof}

\section{Estimating the number of good involutions}
\label{sec: estimate}

In this section, we consider the number of good involutions on $Q_{A}$ in the previous section.

To prove our main result, we need the following facts.

\begin{lemma}\label{lem: order k subgroup of cyclic}
Suppose that $q$ is an odd prime power.
Let $K$ be a subgroup of $\mathbb{F}_{q}^{\ast}$ of order $k$.
Then we have 
\begin{equation*}
    \prod_{\xi \in K} \xi = (-1)^{k+1}.
\end{equation*}
\end{lemma}

\begin{lemma} \label{lem: k-th power of -1}
Suppose that $q$ is an odd prime power and let $k$ be a divisor of $q - 1$.
Then the equation $x^{k} = -1$ has a solution in $\mathbb{F}_{q}^{\ast}$ if and only if $(q-1)/k$ is even.
\end{lemma}

\begin{thm}\label{thm: the number}
Suppose that $q$ is an odd prime power and $n \geq 3$.
Let $d \coloneqq \gcd(n,q-1)$ and let $k \geq 3$ be a divisor of $d$.
Then the following are equivalent:
\begin{enumerate}
    \item There exists a diagonal matrix $A \in \mathrm{SL}(n,q) \setminus Z(\mathrm{SL}(n,q))$ such that the conjugation subquandle $Q_{A}$ is a directly indecomposable CNS quandle and 
    \begin{equation*}
        \lvert \good(Q_{A}) \rvert = k.
    \end{equation*}

    \item At least one of the following is satisfied:
    \begin{enumerate}
        \item $k$ is odd.
        \item $n/k$ is even.
        \item $(q-1)/k$ is even.
    \end{enumerate}
\end{enumerate}
\end{thm}

Note that since $k$ is a divisor of $d = \gcd(n,q-1)$, it follows that $k$ is also a divisor of $q-1$, which implies that there exists a unique subgroup $K$ of $\mathbb{F}_{q}^{\ast}$ of order $k$.

\begin{lemma}\label{lem: (2) implies (1) part 1}
Suppose that $q$ is an odd prime power and $n \geq 3$.
Let $d \coloneqq \gcd(n,q-1)$ and let $k \geq 3$ be a divisor of $d$.
If $k$ is odd or $n/k$ is even, then we have Theorem~\ref{thm: the number} (1).
\end{lemma}
\begin{proof}
Suppose that $k$ is odd or $n/k$ is even.
Let $\mathcal{M}$ denote the multiset consisting of $n/k$ copies of each element in $K$.
We consider a diagonal matrix $A$ such that $\mathcal{M}_{A} = \mathcal{M}$.
By Lemma~\ref{lem: order k subgroup of cyclic}, it follows that 
\begin{equation*}
    \det A = \left(
        \prod_{\xi \in K}\xi
    \right)^{n/k}
    = 
    (-1)^{(k+1)n/k}.
\end{equation*}
Since we assume that $k$ is odd or $n/k$ is even, it follows that $\det A = 1$, i.e. $A \in \mathrm{SL}(n,q)$.
Since $K$ is a group of order $k \geq 3$, it follows that $A \notin Z(\mathrm{SL}(n,q))$.

Moreover, we claim that $A^2 \notin Z(\mathrm{SL}(n,q))$.
Indeed, assume on the contrary that $A^2 \in Z(\mathrm{SL}(n,q))$.
Since $1 \in K$, $A^2$ has $1^2 = 1$ as a diagonal entry, which implies $A^2 = E_n$.
Thus, for all $\xi \in K$, we have $\xi^2 = 1$, i.e. any element $\xi \in K$ is a root of the polynomial $X^{2} - 1$ in the field $\mathbb{F}_{q}$.
However, since the number of roots of the polynomial $X^{2} - 1$ in the field is at most $2$, this contradicts the assumption $\lvert K \rvert = k \geq 3$.
Therefore, we obtain $A^2 \notin Z(\mathrm{SL}(n,q))$.

We now determine $K_{A}$.
For all $\xi \in K$, we have $\xi K = K$, i.e. $K \subseteq K_{A}$.
Since $\mathcal{M}_{A} = \mathcal{M}$, it follows that $\xi\mathcal{M} = \mathcal{M}$ for all $\xi \in K_{A}$, i.e. $K_{A} \subseteq K$.
Thus, we have $K = K_{A}$.

Since $K$ is a group, i.e. $K^{-1} = K$, it follows that $\mathcal{M}^{-1} = \mathcal{M}$. Thus, the identity element $E_{n}$ of $Z(\mathrm{SL}(n,q))$ is in $T_{A}$, i.e. $T_{A} \neq \emptyset$.
By Proposition~\ref{prop: refinement of ta}, it follows that $T_{A} = K_{A}$ and $\lvert \good(Q_{A}) \rvert = k$. 

Therefore, $Q_{A}$ is a directly indecomposable CNS quandle that admits $k$ good involutions.
\end{proof}

\begin{lemma}\label{lem: (2) implies (1) part 2}
Suppose that $q$ is an odd prime power and $n \geq 3$.
Let $d \coloneqq \gcd(n,q-1)$ and let $k \geq 3$ be a divisor of $d$.
If $(q-1)/k$ is even, then we have Theorem~\ref{thm: the number} (1).
\end{lemma}
\begin{proof}
Suppose that $k$ is even, $n/k$ is odd, and $(q-1)/k$ is even.
By Lemma~\ref{lem: k-th power of -1}, there exists $c \in \mathbb{F}_{q}^{\ast}$ such that $c^{k} = -1$. 
Suppose that $K = \{\xi_{1},\ldots,\xi_{k}\}$. Let $\mathcal{M}$ denote the multiset consisting of $n/k$ copies of each element in $cK \coloneqq \{c\xi_{1},\ldots,c\xi_{k}\}$.
Since $k$ is even, it follows by Lemma~\ref{lem: order k subgroup of cyclic} that 
\begin{equation*}
    (c\xi_{1})^{n/k}\cdots (c\xi_{k})^{n/k} = c^{k}\prod_{\xi\in K}\xi = (-1)(-1) = 1.
\end{equation*}

Let $A$ be the diagonal matrix with $\mathcal{M}_{A} = \mathcal{M}$. 
Since $\det A = (c\xi_{1})^{n/k}\cdots (c\xi_{k})^{n/k} = 1$, we have $A \in \mathrm{SL}(n,q)$.
As in the proof of Lemma~\ref{lem: (2) implies (1) part 1}, since $\lvert K \rvert = k \geq 3$, we have $A \notin Z(\mathrm{SL}(n,q))$ and $A^{2} \notin Z(\mathrm{SL}(n,q))$.

Similarly, we find $K = K_{A}$. Since 
\begin{equation*}
    (c^2)^{n} = (c^{k})^{2n/k} = 1,
\end{equation*}
it follows that $c^2 \in Z(\mathrm{SL}(n,q))$.
Moreover, 
\begin{equation*}
    c^2(cK)^{-1} = c^{2}c^{-1}K^{-1} = cK
\end{equation*}
implies that $c^2 \in T_{A}$. Thus, by Proposition~\ref{prop: refinement of ta}, it follows that $T_{A} = c^{2}K_{A}$ and $\lvert \good(Q_{A}) \rvert = k$. 

Therefore, $Q_{A}$ is a directly indecomposable CNS quandle that admits $k$ good involutions.
\end{proof}

\begin{proof}[Proof of Theorem~\ref{thm: the number}]
Since Lemma~\ref{lem: (2) implies (1) part 1} and Lemma~\ref{lem: (2) implies (1) part 2} yield that (2) implies (1), it is sufficient to prove that (1) implies (2).

Suppose that there exists a non-central diagonal matrix $A \in \mathrm{SL}(n,q) \setminus Z(\mathrm{SL}(n,q))$ such that the conjugation subquandle $Q_{A}$ is a directly indecomposable CNS quandle and $\lvert \good(Q_{A}) \rvert = k$.

By Proposition~\ref{prop: refinement of ta}, $\lvert K_{A} \rvert = \lvert \good(Q_{A}) \rvert = k$.
By the definition of the subgroup $K_{A}$, the multiset $\mathcal{M}_{A}$ is $K_{A}$-invariant, 
i.e. for all $x \in \mathbb{F}_{q}^{\ast}$ and all $\xi \in K_{A}$, we have $m_{A}(\xi x) = m_{A}(x)$.
Thus, there exist distinct cosets $c_{1}K_{A}, \ldots, c_{s}K_{A}$ of $K_{A}$ in $\mathbb{F}_q^\ast$ and positive integers $r_{1},\ldots,r_{s}$ such that 
\begin{equation*}
    \mathcal{M}_{A} =  \bigsqcup_{j=1}^{s}r_{j}(c_{j}K_{A}),
\end{equation*}
where $r_{j}(c_{j}K_{A})$ denotes a multiset consisting of $r_{j}$ copies of each element in $c_{j}K_{A}$.
Since $\lvert c_{j}K_{A} \rvert = \lvert K_{A} \rvert = k$ for all $j = 1,\ldots,s$, it follows that $k(r_{1} + \cdots + r_{s}) = n$, i.e. 
\begin{equation*}
    \frac{n}{k} = r_{1} + \cdots + r_{s}.
\end{equation*}

By Lemma~\ref{lem: order k subgroup of cyclic}, the product of all elements in $c_{j}K_{A}$ is given by 
\begin{equation*}
    c_{j}^{k}\prod_{\xi \in K_{A}}\xi = c_{j}^{k}(-1)^{k+1}. 
\end{equation*}
Let $C \coloneqq \prod_{j=1}^{s}c_{j}^{r_{j}}$. By $A \in \mathrm{SL}(n,q)$, it follows that 
\begin{equation*}
    1 = \det A = \prod_{j=1}^{s} (c_{j}^{k} (-1)^{k+1})^{r_{j}}
    = C^{k} (-1)^{(k+1)(r_{1}+\cdots +r_{s})},
\end{equation*}
i.e. we have 
\begin{equation}\label{eq: the number}
    C^{k} (-1)^{(k+1)n/k} = 1.
\end{equation}

If $k$ is odd or $n/k$ is even, then Equation~\eqref{eq: the number} trivially has a solution.
If $k$ is even and $n/k$ is odd, then Equation~\eqref{eq: the number} is 
\begin{equation*}
    C^{k} = -1,
\end{equation*}
and by Lemma~\ref{lem: k-th power of -1}, the existence of its solution is equivalent to the condition that $(q-1)/k$ is even.
Therefore, we obtain (2).
\end{proof}

We now prove that a pair $(n,q)$ satisfying Theorem~\ref{thm: the number} (2) exists for all $k \geq 3$.

\begin{thm}\label{thm: spectrum}
For every integer $k \geq 3$,
there exist infinitely many pairs $(n,q)$ of an integer $n \geq 3$ and an odd prime power $q$ such that $k$ and $(n,q)$ satisfy condition (2) of Theorem~\ref{thm: the number}.
\end{thm}
\begin{proof}
Fix $k \geq 3$.
Let $p$ be an odd prime number coprime to $k$ and let $\phi$ denote Euler's totient function.

Let $q \coloneqq p^{\phi(k)}$. By Euler's Theorem, we have $q = p^{\phi(k)} \equiv 1 \pmod{k}$.
Thus, $k$ is a divisor of $q-1$.

If $k$ is odd, then for all $r \geq 1$ let $n \coloneqq kr$.
Since $k$ is a divisor of both $n$ and $q-1$, it follows that $k$ is a divisor of $\gcd(n,q-1)$.
Therefore, the pair $(n,q)$ and $k$ satisfy condition (2) of Theorem~\ref{thm: the number}.

If $k$ is even, then for all even $r \geq 2$ let $n \coloneqq kr$.
Since $k$ is a divisor of both $n$ and $q-1$, it follows that $k$ is a divisor of $\gcd(n,q-1)$.
Since $n/k = r$ is even, the pair $(n,q)$ and $k$ satisfy condition (2) of Theorem~\ref{thm: the number}.
\end{proof}

\begin{cor}\label{cor: the spectrum}
For all $k \geq 3$, there exist infinitely many pairwise nonisomorphic finite, directly indecomposable CNS quandles that admit exactly $k$ good involutions.
\end{cor}
\begin{proof}
Fix an odd prime power $q$ with $k \mid (q-1)$, and let $K \leq \mathbb{F}_{q}^{\ast}$ have order $k$.
For each positive integer $r$, with $r$ even when $k$ is even, let $A_{r}$ have each element of $K$ as a diagonal entry with multiplicity $r$. Lemma~\ref{lem: (2) implies (1) part 1} gives the required properties. 
The centralizer of $A_{r}$ in $\mathrm{GL}(kr,q)$ is isomorphic to $\mathrm{GL}(r,q)^{k}$, and its determinant map is surjective.
Hence
\begin{equation*}
    \lvert Q_{A_{r}} \rvert 
    =
    \frac{\lvert \mathrm{GL}(kr,q) \rvert}{\lvert \mathrm{GL}(r,q) \rvert^{k}} \to \infty
\end{equation*}
as $r$ tends to infinity through the indicated values. Thus the family contains infinitely many isomorphism classes.
\end{proof}

\begin{prop}\label{prop: one good involution}
For each integer $m \geq 0$, put $q = 5^{2m+1}$ and let 
\begin{equation*}
    A = \operatorname{diag}(1,2,3) \in \mathrm{SL}(3,q),
\end{equation*}
where the entries are viewed in the prime subfield $\mathbb{F}_{5}$.
Then $Q_{A}$ is a finite, directly indecomposable CNS quandle with exactly one good involution. These quandles are pairwise nonisomorphic as $m$ varies.
\end{prop}
\begin{proof}
We have $\det A = 1$ and $A^{2} = \operatorname{diag}(1,4,4)$, which is not scalar. Thus Proposition~\ref{prop: directly indecomposable cn} shows that $Q_{A}$ is connected, directly indecomposable, and noninvolutory. Since $A^{-1} = \operatorname{diag}(1,3,2)$, Lemma~\ref{lem: conjugacy class and multiset} shows that $A^{-1}$ is conjugate to $A$ in $\mathrm{SL}(3,q)$.
Moreover, $q \equiv 2 \pmod 3$, so $Z(\mathrm{SL}(3,q)) = \{E_{3}\}$. Proposition~\ref{prop: refinement of ta} therefore gives $\good(Q_{A}) = \{x \mapsto x^{-1}\}$. The three eigenvalues of $A$ are distinct, so its centralizer in $\mathrm{SL}(3,q)$ has order $(q-1)^{2}$. Consequently,
\begin{equation*}
    \lvert Q_{A} \rvert = \frac{\lvert \mathrm{SL}(3,q) \rvert}{(q-1)^2} 
    = q^3 (q+1)(q^2 + q + 1).
\end{equation*}
These orders strictly increase with $m$.
\end{proof}

We next provide an example of a family of directly indecomposable CNS quandles in $\mathrm{SL}(n,q)$ admitting exactly two good involutions.

\begin{prop}\label{prop: SL(4s,7)}
Let $s \geq 1$ be a positive integer and let $\mathrm{SL}(4s,7)$ denote the special linear group over the finite field $\mathbb{F}_{7}$.
Let 
\begin{equation*}
    A_{s} \coloneqq \operatorname{diag}(2,3,4,5,2,3,4,5,\ldots,2,3,4,5) \in \mathrm{SL}(4s,7)
\end{equation*} be a non-central diagonal matrix. 
Then for every $s \geq 1$, $Q_{A_{s}}$ is a directly indecomposable CNS quandle that admits $2$ good involutions.
These quandles are pairwise nonisomorphic as $s$ varies.
\end{prop}
\begin{proof}
Since 
\begin{equation*}
    A_{s}^{2} = \operatorname{diag}(4,2,2,4,\ldots,4,2,2,4) \notin Z(\mathrm{SL}(4s,7)),
\end{equation*}
it follows by Proposition \ref{prop: directly indecomposable cn} that $Q_{A_{s}}$ is a directly indecomposable connected noninvolutory quandle.

The multiset $\mathcal{M}_{A_{s}}$ of $A_{s}$ is 
\begin{equation*}
    \mathcal{M}_{A_{s}} = [2,3,4,5,\ldots,2,3,4,5].
\end{equation*}
Since 
\begin{align*}
    \mathcal{M}_{A_{s}}^{-1}
    &= [4,5,2,3,\ldots,4,5,2,3] = \mathcal{M}_{A_{s}}, \\
    (-1)\mathcal{M}_{A_{s}}^{-1}
    &= [-4,-5,-2,-3,\ldots,-4,-5,-2,-3] \\
    &= [3,2,5,4,\ldots,3,2,5,4] = \mathcal{M}_{A_{s}}, \\
    2\mathcal{M}_{A_{s}}^{-1}
    &= [1,3,4,6,\ldots,1,3,4,6] \neq \mathcal{M}_{A_{s}}, \\
    (-2)\mathcal{M}_{A_{s}}^{-1}
    &= [-1,-3,-4,-6,\ldots,-1,-3,-4,-6] \\
    &= [6,4,3,1,\ldots,6,4,3,1] \neq \mathcal{M}_{A_{s}}, \\
    3\mathcal{M}_{A_{s}}^{-1}
    &= [5,1,6,2,\ldots,5,1,6,2] \neq \mathcal{M}_{A_{s}}, \\
    (-3)\mathcal{M}_{A_{s}}^{-1}
    &= [-5,-1,-6,-2,\ldots,-5,-1,-6,-2] \\
    &= [2,6,1,5,\ldots,2,6,1,5] \neq \mathcal{M}_{A_{s}},
\end{align*}
it follows that $T_{A_{s}} = \{1,-1\}$. 
By Proposition~\ref{prop: refinement of ta}, $\lvert \good (Q_{A_{s}}) \rvert = 2$ for every $s\geq 1$.
Finally, each of the four distinct eigenvalues of $A_{s}$ has multiplicity $s$. The determinant map on its centralizer in $\mathrm{GL}(4s,7)$ is surjective, and therefore
\begin{equation*}
    \lvert Q_{A_{s}} \rvert = \frac{\lvert \mathrm{GL}(4s,7) \rvert}{\lvert\mathrm{GL}(s,7)\rvert^4} \to \infty
\end{equation*}
as $s \to \infty$.
Thus this family contains infinitely many pairwise nonisomorphic quandles.
\end{proof}

\begin{proof}[Proof of Theorem~\ref{main thm: 2}]
Combine Proposition~\ref{prop: one good involution} for $k = 1$, Proposition~\ref{prop: SL(4s,7)} for $k = 2$, and Corollary~\ref{cor: the spectrum} for $k \geq 3$.
\end{proof}

\section{Examples}
\label{sec: example}

\begin{example}\label{eg: SL(3,7)}
Let $\mathrm{SL}(3,7)$ denote the special linear group over $\mathbb{F}_{7}$.
Let 
\begin{equation*}
    A \coloneqq \operatorname{diag}(1,2,4) \in \mathrm{SL}(3,7)
\end{equation*} be a non-central diagonal matrix. 
Then $Q_{A}$ is a directly indecomposable CNS quandle that admits $3$ good involutions.
\end{example}
\begin{proof}
Since $A^2 = \operatorname{diag}(1,4,2) \notin Z(\mathrm{SL}(3,7))$, it follows by Proposition \ref{prop: directly indecomposable cn} that $Q_{A}$ is a directly indecomposable connected noninvolutory quandle.

The multiset $\mathcal{M}_{A}$ of $A$ is $\mathcal{M}_{A} = [1,2,4]$. 
Since 
\begin{align*}
    \mathcal{M}_{A}^{-1} &= [1,4,2] = \mathcal{M}_{A}, \\
    2\mathcal{M}_{A}^{-1} &= [2,1,4] = \mathcal{M}_{A}, \\
    4\mathcal{M}_{A}^{-1} &= [4,2,1]  = \mathcal{M}_{A},
\end{align*}
it follows that $\lvert T_{A} \rvert = 3 = \gcd(3,7-1)$, i.e. $\lvert \good (Q_{A}) \rvert = 3$ by Theorem \ref{thm: the number}.
\end{proof}

While the previous examples concerned conjugation subquandles arising from diagonal matrices, we now present an example arising from a non-diagonal matrix in $\mathrm{SL}(n,q)$.

\begin{example}\label{eg: SL(4,5)}
Let $\mathrm{SL}(4,5)$ denote the special linear group over $\mathbb{F}_{5}$.
Let 
\begin{equation*}
    A \coloneqq 
    \begin{bmatrix}
        2 & 1 & 0 & 0 \\
        0 & 2 & 0 & 0 \\
        0 & 0 & 3 & 1 \\
        0 & 0 & 0 & 3
    \end{bmatrix}
    \in \mathrm{SL}(4,5)
\end{equation*}
be a non-central matrix.
Then $Q_{A}$ is a directly indecomposable CNS quandle that admits $2$ good involutions.
\end{example}
\begin{proof}
Since 
\begin{equation*}
    A^2
    =
    \begin{bmatrix}
        4 & 4 & 0 & 0 \\
        0 & 4 & 0 & 0 \\
        0 & 0 & 4 & 1 \\
        0 & 0 & 0 & 4
    \end{bmatrix}
    \notin Z(\mathrm{SL}(4,5)),
\end{equation*}
Proposition~\ref{prop: directly indecomposable cn} implies that $Q_{A}$ is a directly indecomposable connected noninvolutory quandle.

We claim that $A^{-1}, 4A^{-1} \in X_{A}$, whereas $2A^{-1}, 3A^{-1} \notin X_{A}$.
Indeed, direct calculations in $\mathbb{F}_5$ give
\begin{align*}
    A^{-1}
    &=
    \begin{bmatrix}
        3 & 1 & 0 & 0 \\
        0 & 3 & 0 & 0 \\
        0 & 0 & 2 & 1 \\
        0 & 0 & 0 & 2
    \end{bmatrix}
    =
    \begin{bmatrix}
        0 & 0 & 1 & 0 \\
        0 & 0 & 0 & 1 \\
        1 & 0 & 0 & 0 \\
        0 & 1 & 0 & 0
    \end{bmatrix}
    \begin{bmatrix}
        2 & 1 & 0 & 0 \\
        0 & 2 & 0 & 0 \\
        0 & 0 & 3 & 1 \\
        0 & 0 & 0 & 3
    \end{bmatrix}
    \begin{bmatrix}
        0 & 0 & 1 & 0 \\
        0 & 0 & 0 & 1 \\
        1 & 0 & 0 & 0 \\
        0 & 1 & 0 & 0
    \end{bmatrix},\\
    2A^{-1}
    &=
    \begin{bmatrix}
        1 & 2 & 0 & 0 \\
        0 & 1 & 0 & 0 \\
        0 & 0 & 4 & 2 \\
        0 & 0 & 0 & 4
    \end{bmatrix}, \\
    3A^{-1}
    &=
    \begin{bmatrix}
        9 & 3 & 0 & 0 \\
        0 & 9 & 0 & 0 \\
        0 & 0 & 6 & 3 \\
        0 & 0 & 0 & 6
    \end{bmatrix}
    =
    \begin{bmatrix}
        4 & 3 & 0 & 0 \\
        0 & 4 & 0 & 0 \\
        0 & 0 & 1 & 3 \\
        0 & 0 & 0 & 1
    \end{bmatrix}, \\
    4A^{-1}
    &=
    \begin{bmatrix}
        12 & 4 & 0 & 0 \\
        0 & 12 & 0 & 0 \\
        0 & 0 & 8 & 4 \\
        0 & 0 & 0 & 8
    \end{bmatrix}
    =
    \begin{bmatrix}
        2 & 4 & 0 & 0 \\
        0 & 2 & 0 & 0 \\
        0 & 0 & 3 & 4 \\
        0 & 0 & 0 & 3
    \end{bmatrix} \\
    &=
    \begin{bmatrix}
        4 & 0 & 0 & 0 \\
        0 & 1 & 0 & 0 \\
        0 & 0 & 4 & 0 \\
        0 & 0 & 0 & 1
    \end{bmatrix}
    \begin{bmatrix}
        2 & 1 & 0 & 0 \\
        0 & 2 & 0 & 0 \\
        0 & 0 & 3 & 1 \\
        0 & 0 & 0 & 3
    \end{bmatrix}
    \begin{bmatrix}
        4 & 0 & 0 & 0 \\
        0 & 1 & 0 & 0 \\
        0 & 0 & 4 & 0 \\
        0 & 0 & 0 & 1
    \end{bmatrix},
\end{align*}
showing that $A^{-1}, 4A^{-1} \in X_{A}$.
On the other hand, $2A^{-1}$ and $3A^{-1}$ have eigenvalues $\{1, 1, 4, 4\}$ and $\{4, 4, 1, 1\}$, respectively, which are different from the multiset of eigenvalues of $A$ (namely $\{2, 2, 3, 3\}$). Thus, $2A^{-1}, 3A^{-1} \notin X_{A}$.

Therefore, the central elements $z \in Z(\mathrm{SL}(4,5))$ satisfying $zA^{-1}\in X_{A}$ are exactly $E_4$ and $4E_4$, and by \cite[Corollary~6.11]{T2505}, we conclude $\lvert \good(Q_{A}) \rvert = 2$.
\end{proof}

\subsection*{AI use statement}
The initial concrete instance in Example~\ref{eg: SL(3,7)} was suggested by Google Gemini 3.6 thinking.
The authors subsequently verified its correctness, and generalized the construction into the comprehensive framework presented in this paper.
The authors used ChatGPT 6 Astra to help extend the theorems they had obtained.
During the preparation of this work, the authors used Google Gemini 3.6 thinking and ChatGPT 6 Astra to assist with language editing, improving the logical clarity of the manuscript and verifying specific calculations. The authors reviewed and edited the content as necessary and take full responsibility for the mathematical content.
\bibliographystyle{alpha}
\bibliography{cns}
\end{document}